\documentclass[a4paper]{amsart}
\usepackage[T1]{fontenc}
\usepackage{mathtools,amssymb,booktabs}
\usepackage{enumitem,needspace}
\usepackage{anysize}
\marginsize{2cm}{2cm}{2cm}{2cm}  
\usepackage{tikz}
\usepackage[hidelinks]{hyperref}
\hypersetup{pdftitle={Sharp vertex counts for counterexamples to Smilansky's vertex--facet conjecture}}

\DeclarePairedDelimiter\paren{(}{)}

\newtheorem{theorem}{Theorem}
\newtheorem{lemma}[theorem]{Lemma}
\newtheorem{corollary}[theorem]{Corollary}

\theoremstyle{remark}
\newtheorem*{example}{Example}

\newcommand{\R}{\mathbb R}
\newcommand{\rint}{\operatorname{rint}}
\newcommand{\conv}{\operatorname{conv}}

\newcommand{\V}{\mathcal{V}}
\newcommand{\dep}{\operatorname{dep}}

\newcommand{\Gale}{\mathcal G}

\newcommand{\wa}{\mathord{\bullet}}
\newcommand{\wb}{\mathord{\circ}}
\newcommand{\wx}{\mathord{\odot}}

\title[Smilansky's vertex--facet conjecture]{Sharp vertex counts for counterexamples\\
to Smilansky's vertex--facet conjecture}
\author{Guillermo Pineda-Villavicencio}
\address{School of Information Technology, Deakin University, Australia}
\email{\texttt{guillermo.pineda@deakin.edu.au}}
\date{\today}
\usepackage{setspace}
\begin{document}
\begin{abstract}
In 1987, Smilansky conjectured an upper bound on the number of
vertices of an indecomposable $d$-dimensional polytope with a given
number of facets. We show that, in every dimension $d\ge4$,
every counterexample with the fewest vertices has exactly $d+3$
facets and exceeds the conjectured bound by one vertex.
Among indecomposable $d$-polytopes with $d+3$ facets, the maximum
number of vertices exceeds the conjectured bound by
$\binom{\lfloor d/2\rfloor}{2}$. Every integer strictly above the conjectured bound and up to this
maximum is attained as the vertex count of such a polytope. 
The proofs rely on a simple application of Gale diagrams.
\end{abstract}
\maketitle

\section{Introduction}

A homothety of $\R^d$ has the form $x\mapsto\alpha x+b$, with
$\alpha\ge0$ and $b\in\R^d$. For polytopes $Q$ and $R$ in $\R^d$, their Minkowski sum is
$Q+R=\{q+r\mid q\in Q,\ r\in R\}$. A polytope $P$ is (Minkowski)
\emph{indecomposable} if in every expression $P=Q+R$ both
summands are homothetic to $P$; otherwise, it is \emph{decomposable}.

We call a $d$-dimensional polytope a $d$-polytope for short.  The \emph{dual polytope} $P^*$ of a polytope $P$ with $0_d$ in its interior 
is defined as $\{z\in\R^d\mid z\cdot y\le1\text{ for all }y\in P\}$; whenever necessary, we translate a polytope so that the origin
lies in its interior before taking its dual. A \emph{cyclic $d$-polytope} $C(n,d)$ is the convex hull of
$n\ge d+1$ distinct points on the moment curve
$\mu_d(x)=(x,x^2,\ldots,x^d)^t$ in $\R^d$. 
 
Write $f_k(P)$ for the number of $k$-dimensional faces ($k$-faces
for short) of $P$ and $\phi_k(d,f)$ for the largest number of $k$-faces
of a $d$-polytope with $f$ $(d-1)$-faces (called \emph{facets}).
By McMullen's upper bound theorem \cite{McM70a}, this maximum
is attained by $C(f,d)^*$.

Smilansky conjectured \cite[Conjecture~6.12]{Smi87} that an
indecomposable $d$-polytope $P$ with $f=f_{d-1}(P)$ satisfies
\begin{equation}\label{eq:bound}
 f_0(P)\le 1+\phi_0(d-1,f-1)
 =1+\binom{f-1-\lfloor d/2\rfloor}{f-d}
     +\binom{f-1-\lceil d/2\rceil}{f-d}
 \qquad(d\ge3).
\end{equation}
If $P$ is a pyramid over a $(d-1)$-polytope $F$ and has $f$ facets, then
$f=f_{d-2}(F)+1$. Hence
\[
 f_0(P)=1+f_0(F)\le 1+\phi_0(d-1,f-1).
\]
In particular, every counterexample is nonpyramidal.

Smilansky proved the conjecture in dimension three, where it
asserts that an indecomposable polytope has at most as many
vertices as facets. Padrol and Poullot~\cite[\S3.3.2]{PadPou25}
found two four-dimensional counterexamples and asked whether any
exist in higher dimensions. Pineda-Villavicencio~\cite{Pin26} found
two more in dimension four and one in dimension six. Here we
construct counterexamples in every dimension $d\ge4$ and determine
the least possible number of vertices in each dimension.

\begin{theorem}\label{thm:min-max}
Let $d\ge4$ and set $B:=1+\phi_0(d-1,d+2)$.
\begin{enumerate}[label=\textup{(\roman*)}]
\item The least number of vertices of a $d$-dimensional
counterexample to Smilansky's conjecture is $B+1$.
Every counterexample attaining this minimum has exactly
$d+3$ facets.

\item Among indecomposable $d$-polytopes with exactly $d+3$ facets,
the largest number of vertices is
\[
 B+\binom{\lfloor d/2\rfloor}{2}.
\]
Every integer from $B+1$ to this maximum is attained as the vertex
count of a rational indecomposable $d$-polytope with $d+3$ facets.
\end{enumerate}
\end{theorem}

We use standard Gale diagrams for the upper bound and affine Gale
diagrams for the constructions.

\subsection{Declaration on the use of generative AI and AI-assisted technologies}
\label{subsec:acknowledments-ai}

OpenAI's GPT-6 Astra~\cite{OpenAIChatGPT} provided the initial
insight that $d$-polytopes with $d+3$ facets yield counterexamples
to Smilansky's conjecture.
The author then developed a proof based on Gale diagrams, with
further assistance from GPT-6 Astra in proofreading the manuscript,
refining the presentation of the proof, and generating the initial
versions of Figures~\ref{fig:gale} and \ref{fig:interval-blocks}. 
 The author takes full responsibility for the manuscript's content and correctness. 

\section{Preliminaries}\label{sec:preliminaries}

\subsection*{Gale transforms}
Let $P$ be a $d$-polytope with $0_d\in\operatorname{int}P$.
Set $f:=f_{d-1}(P)$ and $V:=\V(P^*)$, and fix an ordering
$(v_1,\ldots,v_f)$ of $V$.
Following \cite[Definition~2.14.4]{Pin24}, start with the space of
affine dependences of $V$
\[
 \dep V:=\left\{a=(a_1,\ldots,a_f)^t\in\R^f
 \,\middle|\, \sum_{i=1}^f a_i=0,\quad\sum_{i=1}^f a_i v_i=0_d\right\}.
\]
For each $i$, set $\widehat v_i:=\binom{v_i}{1}$ and set
$\widehat V:=(\widehat v_1,\ldots,\widehat v_f)$, with the vectors
as columns. 
Set $r:=f-d-1$, let $y_1,\ldots,y_r$ be a basis of $\dep V$,
and set $Y:=(y_1,\ldots,y_r)$. The \emph{Gale transform}
$\Gale(V)=(\Gale(v_1),\ldots,\Gale(v_f))$ is the vector configuration in $\R^r$
in which the $i$th row of $Y$ gives the coordinates of $\Gale(v_i)$. The Gale transform is a sequence, so equal vectors arising from distinct
vertices are counted with multiplicity. 
The vectors of $\Gale(V)$ linearly span $\R^r$
and sum to $0_r$ \cite[Proposition~2.14.7]{Pin24}.

Let $W$ be a nonempty proper subset of $V$ and let $\Gale(W)$ be the
restriction of $\Gale(V)$ to $W$. By the Gale face criterion
\cite[Theorem~2.14.8]{Pin24},
\begin{equation}\label{eq:gale-face}
 \conv W\text{ is a face of }P^*
 \quad\Longleftrightarrow\quad
 0_r\in\rint\bigl(\conv(\Gale(V\setminus W))\bigr).
\end{equation}
Here $\rint$ denotes relative interior.

\subsection*{Gale diagrams}
A \emph{Gale diagram} of $P^*$ is a configuration of $f$ vectors in
$\R^r$ that gives the face lattice of $P^*$ by the test in
\eqref{eq:gale-face} \cite[\S2.14]{Pin24}. Multiplying the vectors of
$\Gale(V)$ by individual positive scalars gives a Gale diagram. The \emph{standard Gale diagram}
$\Gale'(V)=(\Gale'(v_1),\ldots,\Gale'(v_f))$ associated with $\Gale(V)$ is obtained
by setting
\[
 \Gale'(v_i)=
 \begin{cases}
  0_r & \text{if }\Gale(v_i)=0_r,\\[2pt]
  \Gale(v_i)/\|\Gale(v_i)\| & \text{otherwise}.
 \end{cases}
\]
For $r=2$, draw the unit circle and extend each nonzero direction
to a diameter. Mark the endpoint of each nonzero vector of $\Gale'(V)$
and record any zero vectors at the origin. A Gale diagram of $P^*$ contains a zero vector if and only if
$P^*$ is a pyramid \cite[Theorem~2.14.10]{Pin24}.

By \eqref{eq:gale-face}, the complements of the vertex sets of facets
correspond to the inclusion-minimal subsequences of $\Gale(V)$ whose
convex hull contains $0_r$ in its relative interior. We call each such
subsequence a \emph{cofacet}. For a configuration $\Gale$ of nonzero planar vectors, let
$N(\Gale)$ count \emph{antipodal pairs} (pairs of vectors on opposite
rays from $0_2$) and \emph{cofacet triangles} (triples whose convex
hull contains $0_2$ in its interior), with multiplicity.
Every cofacet of a planar Gale diagram without zero vectors is of
one of these two types. Thus if $\Gale$ is such a Gale diagram of
$P^*$, then $N(\Gale)=f_{d-1}(P^*)=f_0(P)$.

\begin{lemma}[Half-plane condition, {\cite[Theorem~20(i)]{GruShe69}}]
\label{lem:half-plane}
A sequence of $d+3$ vectors in $\R^2$ is a Gale diagram of a
$d$-polytope with $d+3$ vertices if and only if every open
half-plane bounded by a line through $0_2$ contains at least
two of the vectors.
\end{lemma}

\subsection*{Affine Gale diagrams}

An \emph{affine Gale diagram} is obtained by centrally projecting
the nonzero vectors of a Gale transform onto an affine hyperplane
that avoids the origin \cite[\S2.14]{Pin24}. Here we work in $\R^2$.
Choose a unit vector $a$ such that $a\cdot\Gale(v_i)\ne0$ for every
nonzero Gale vector $\Gale(v_i)$.  Set $H:=\{z\in\R^2\mid a\cdot z=1\}$.

Take $a$ as the first basis vector of $\R^2$ and choose the second
basis vector parallel to $H$. In these coordinates, $a\cdot z$ is
the first coordinate of $z$, so $H$ has equation $x=1$.
If $\Gale(v_i)=(x_i,y_i)^t\ne0_2$, then $x_i\ne0$, and the line
through $0_2$ and $\Gale(v_i)$ meets $H$ at
\[
 \Gale_a(v_i)
 =\frac{\Gale(v_i)}{a\cdot\Gale(v_i)}
 =\paren*{1,\frac{y_i}{x_i}}^t. 
\]
Identifying $H$ with $\R$ by its second coordinate, we represent
$\Gale_a(v_i)$ by the point $y_i/x_i$. If $x_i>0$, the point is
positive and is drawn as a black dot. If $x_i<0$, the point is
negative and is drawn as a white dot. Conversely, a black point at $y_i/x_i$ represents the ray through
$(1,y_i/x_i)^t$, and a white point at $y_i/x_i$ represents the opposite ray. We write $\Gale_a^+(V)$ and
$\Gale_a^-(V)$ for the configurations of positive and negative
points, respectively. A zero Gale vector is recorded as a special
point. We consider only affine Gale diagrams without special points. We list the affine points in increasing order, using $\wa$
for a black point, $\wb$ for a white point, and $\wx$ for a
coincident pair of opposite colours.

\begin{lemma}[Affine face criterion,  {\cite[Theorem~2.14.23]{Pin24}}]
\label{lem:affine-face}
Set $V:=\V(P^*)$ and let $\Gale_a(V)$ be an affine Gale diagram
of $V$ with no special points. Let $W$ be a nonempty proper subset
of $V$ and set $U:=V\setminus W$. Then $\conv W$ is a face of $P^*$
if and only if
\[
 \rint\conv\Gale_a^+(U)\cap\rint\conv\Gale_a^-(U)
 \ne\varnothing.
\]
\end{lemma}

By Lemma~\ref{lem:affine-face}, a cofacet in a one-dimensional
affine Gale diagram with no special points consists either of two coincident points of opposite colours
or of three points, one of which lies strictly between two points
of the other colour. In the standard Gale diagram, these correspond
to an antipodal pair and a cofacet triangle, respectively.

\begin{lemma}[Affine half-plane condition, {\cite[Theorem~2.14.25]{Pin24}}]
\label{lem:affine-half-plane}
Let $\Gale_a$ be a configuration of $d+3$ black and white points
affinely spanning $\R$. Then $\Gale_a$ is an affine Gale diagram
of a nonpyramidal $d$-polytope with $d+3$ vertices if and only if,
for every $s\in\Gale_a$, both of the following conditions hold.
\begin{enumerate}[label=\textup{(\roman*)}]
\item The number of black points strictly to the left of $s$
plus the number of white points strictly to its right is at
least two.
\item The number of white points strictly to the left of $s$
plus the number of black points strictly to its right is at
least two.
\end{enumerate}
\end{lemma}

\subsection*{Minkowski indecomposability}
\begin{lemma}[McMullen's criterion, {\cite[p.~88]{McM73}, \cite[Theorem~7]{WanYos26}}]
\label{lem:mcmullen-criterion}
Let $P$ be a $d$-polytope with $0_d\in\operatorname{int}P$.
Set $V:=\V(P^*)$ and $r:=f_{d-1}(P)-d-1$, and let $\mathcal C$
be the family of cofacets of the standard Gale diagram $\Gale'(V)$.
Then $P$ is indecomposable if and only if
\[
 \bigcap_{S\in\mathcal C}\conv S=\{0_r\}.
\]
Equivalently, $P$ is decomposable if and only if
$\dim\bigl(\bigcap_{S\in\mathcal C}\conv S\bigr)>0$.
\end{lemma}

\begin{corollary}[Indecomposability criterion,  {Wang and Yost \cite[proof of Proposition~1]{WanYos26}}]\label{cor:criterion}
A nonpyramidal $d$-polytope with $d+3$ facets is indecomposable
if and only if the standard Gale diagram of its dual contains
antipodal pairs on two distinct diameters.
\end{corollary}
\begin{proof}
In the plane, every cofacet is an antipodal pair or a triple whose
triangle contains $0_2$ in its interior. The triangular hulls contain
a common neighbourhood of $0_2$. The segment of each antipodal pair
is a diameter, and the intersection of two distinct diameters is
$\{0_2\}$. If the antipodal pairs lie on at most one diameter, the intersection of the
cofacet hulls has positive dimension. McMullen's criterion gives the
result.
\end{proof}

\begin{corollary}[Affine indecomposability criterion]\label{cor:affine-criterion}
Let $P$ be a nonpyramidal $d$-polytope with $d+3$ facets. Then $P$
is indecomposable if and only if the affine Gale diagram of $P^*$
has two distinct positions on the affine line, each occupied by
both a black point and a white point.
\end{corollary}

\begin{proof}
A line through $0_2$ containing a Gale vector meets the projection
line $H$ in a single point. Both colours occur at that point exactly
when both rays of the line contain Gale vectors, equivalently, when
the standard Gale diagram has an antipodal pair on the corresponding
diameter. Distinct diameters give distinct points of $H$, so the
result follows from Corollary~\ref{cor:criterion}.
\end{proof}
\subsection*{Cyclic polytopes}
\begin{lemma}[Gale's evenness condition {\cite[Theorem~2.9.4]{Pin24}}]
\label{lem:gale-evenness}
Let $v_1,\ldots,v_n$ be the vertices of the cyclic polytope $C(n,d)$
in their order along the moment curve. A set $F$ of $d$ vertices is
the vertex set of a facet if and only if, for every $i<j$ with
$v_i,v_j\notin F$, the number of vertices of $F$ strictly between
$v_i$ and $v_j$ is even.

In particular, when $n=d+3$, the complement of
$\{v_i,v_j,v_\ell\}$, with $i<j<\ell$, is the vertex set of a facet
if and only if $i$ and $\ell$ have the same parity and $j$ has the
opposite parity.
\end{lemma}

\section{Proof of Theorem~\ref{thm:min-max}}

\subsection*{The minimum number of vertices} 
Let $P$ be a counterexample in dimension $d\ge4$ with $f$ facets. Then $P$ is nonpyramidal. 
If $f=d+2$, the standard Gale diagram of $P^*$ lies in $\R$
and every cofacet has convex hull $[-1,1]$.
By McMullen's criterion (Lemma~\ref{lem:mcmullen-criterion}),
$P$ would be decomposable. Since a $d$-polytope with $d+1$
facets is a simplex, we must have $f\ge d+3$. 

 Since $P$ violates
\eqref{eq:bound}, we have
\begin{equation}\label{eq:counterexample-vertices}
 f_0(P)\ge 2+\phi_0(d-1,f-1)\ge 2+\phi_0(d-1,d+2).
\end{equation}
The second inequality is strict if $f>d+3$, as the right-hand side of
\eqref{eq:bound} increases
strictly with $f$.

Set $h:=\lfloor d/2\rfloor$. By duality and the upper bound theorem,
$\phi_0(d,d+3)=f_{d-1}(C(d+3,d))$. Applying the formula for the number of
facets of a cyclic polytope to $C(d+2,d-1)$ and $C(d+3,d)$, and using
Pascal's identity $
\binom{n}{k}=\binom{n-1}{k-1}+\binom{n-1}{k}$, we obtain
\begin{align}
 B+1&=2+\phi_0(d-1,d+2)=2+\binom{\lceil d/2\rceil+2}{3}+\binom{h+2}{3},\label{eq:min}\\
 \phi_0(d,d+3)&=\binom{h+3}{3}
+\binom{\lceil d/2\rceil+2}{3}=B+\binom{h+2}{2}-1. \label{eq:gap}
\end{align}
In particular, $\phi_0(d,d+3)-2h=B+\binom{h}{2}$.

\subsection*{Opening two diameters}
To \emph{open a diameter} $[u,v]$, fix $u$ and turn $v$ slightly
about $0_2$ to $v_\varepsilon$. For instance, if the diameter is horizontal and
the turn is downwards, then $0_2$ and every vector $w$ of the diagram
above the old diameter are above the line $uv_\varepsilon$ for a
sufficiently small turn. Originally, $0_2$
lay strictly on the interior sides of the lines through $u,w$
and $v,w$. These strict relations persist under sufficiently
small turns. Thus $uv_\varepsilon w$ is a cofacet triangle.

\begin{lemma}\label{lem:opening}
Let $P$ be an indecomposable nonpyramidal $d$-polytope with $d+3$
facets. Then
\[
 f_0(P)\le \phi_0(d,d+3)-2h=B+\binom{h}{2},
 \qquad h=\lfloor d/2\rfloor.
\]
\end{lemma}

\begin{proof} It suffices to construct a $d$-polytope with $d+3$ facets and at
least $f_0(P)+2h$ vertices, since $\phi_0(d,d+3)$ is the largest
number of vertices of any $d$-polytope with $d+3$ facets.

Let $\Gale$ be the standard Gale diagram of $P^*$. Since $P$ is
nonpyramidal, $\Gale$ has no zero vector. By
Corollary~\ref{cor:criterion}, $\Gale$ contains antipodal pairs
$(a,-a)$ and $(b,-b)$ on distinct diameters. The cofacets of $\Gale$
correspond to the facets of $P^*$, so $N(\Gale)=f_0(P)$.

\textbf{Breaking the other antipodal pairs.}
Keep $a,-a,b,-b$ fixed. Perturb the remaining vectors on the unit
circle so that the two fixed pairs are the only pairs on a common
line through $0_2$. We may do this one vector at a time, avoiding
the finitely many lines through $0_2$ and a vector already placed.
Take the perturbations small enough to preserve every cofacet triangle.

Consider an antipodal pair $(u,v)$ broken by this perturbation,
and let $u',v'$ denote the respective positions of $u,v$ after
the perturbation. The original diameter $uv$ differs from at least
one of the two fixed diameters, say the one with endpoints $b,-b$.
The line through $u,v$ strictly separates $b$ from $-b$, so the line
through $u',v'$ still separates them for sufficiently small
perturbations. Since $u',v'$ are no longer antipodal, this line
misses $0_2$. Choose $w\in\{b,-b\}$ on the same side of the line
through $u',v'$ as $0_2$. For sufficiently small perturbations,
$u'v'w$ is then a cofacet triangle.

The triangle is new because $0_2$ originally lay on its edge $uv$.
Moreover, $(u,v)$ was the unique antipodal pair among $u,v,w$, since
$w$ lay off the diameter $uv$. Thus the three original vectors
determine which broken pair produced the triangle. Distinct broken
pairs consequently give distinct new cofacet triangles. Every
existing cofacet triangle survives, and every broken pair contributes
at least one new cofacet triangle in its place. Hence the cofacet count does not decrease.

\textbf{Opening the two fixed pairs.}
Consider first $(a,-a)$. Since the other $d+1$ vectors all lie off
the line through $a$ and $-a$, one of the two open half-planes
bounded by this line contains at least $\lceil(d+1)/2\rceil=h+1$
vectors. Take the line through $a$ and $-a$ to be horizontal and this
half-plane to be the upper one. Keep $a$ fixed and turn $-a$
slightly downwards to $a'$. For every vector $w$ in the upper
half-plane, $aa'w$ is a new cofacet triangle. 

We have lost one antipodal pair and gained at least $h+1$ distinct
cofacet triangles. Taking the turn small enough to preserve all
existing cofacet triangles gives a net gain of at least $h$.

The pair $(b,-b)$ is still antipodal. We may choose the first turn
small enough that $a'$ stays off the diameter line through $b,-b$.
Thus all the other $d+1$ vectors lie off this line, and the same count
applies. Keep $b$ fixed and turn $-b$ into the half-plane opposite one
containing at least $h+1$ of the other vectors. Choose the turn small
enough to preserve all cofacet triangles, including those gained in the
first turn. The second opening therefore gives a further net gain of
at least $h$.

Sufficiently small perturbations preserve the half-plane
condition (Lemma~\ref{lem:half-plane}), so the final
configuration is a Gale diagram of the dual $Q^*$ of a
$d$-polytope $Q$ with $d+3$ facets. The two openings have
increased the cofacet count by at least $2h$. Hence
\[
 f_0(P)+2h\le f_0(Q)\le\phi_0(d,d+3).
\]
Rearranging proves the lemma.
\end{proof}

Lemma~\ref{lem:opening} establishes the upper bound in Theorem~\ref{thm:min-max}(ii).

To realise the required vertex counts, we construct configurations
of coloured points on the line and show that they are affine Gale
diagrams of $d$-polytopes with $d+3$ vertices whose duals are
indecomposable. The cofacets of these diagrams correspond to
the vertices of the duals.

\subsection*{Closing blocks}

Arrange $d+3$ distinct points from left to right with alternating
colours. For even $d$, take $h+1$ blocks of the form $\wa\wb$
followed by a single black point. For odd $d$, take $h+2$
blocks of the form $\wb\wa$. We call these two-point blocks
\emph{open}. \emph{Close} a block by bringing its two points
to the same position between their original positions, turning
it into $\wx$.

\begin{lemma}\label{lem:closing-blocks}
Closing any $t\ge2$ blocks of the above configuration gives an
affine Gale diagram of a $d$-polytope whose dual is indecomposable
and has $d+3$ facets and exactly
\begin{equation}\label{eq:levels}
 N_t:=\phi_0(d,d+3)-th
\end{equation}
vertices.
\end{lemma}

 \begin{proof}
Regardless of which blocks are closed, the configuration affinely
spans $\R$. There are at least $h+1\ge3$ blocks, and at most one
contains any given point $s$ of the configuration. Each other block
lies entirely to one side of $s$ and contains one point of each
colour, so it contributes one point to each count in
Lemma~\ref{lem:affine-half-plane}. Thus the configuration is an
affine Gale diagram of a $d$-polytope with $d+3$ vertices.

When all blocks are open, the colours alternate throughout, so
the cofacets are exactly the triples with alternating colours.
By Lemma~\ref{lem:gale-evenness}, these correspond to the
facets of $C(d+3,d)$, or equivalently, to the vertices of
$C(d+3,d)^*$. Thus the initial cofacet count is $\phi_0(d,d+3)$.

Since the two points of an open block are consecutive, closing
it preserves the order and colours of every triple containing
at most one of them. Thus the three-point cofacets that disappear
are exactly those containing both points of the block. It follows that $h+1$ three-point cofacets disappear. Indeed, for a block of the form
$\wa\wb$, the third point of a cofacet containing the block must be white if
it lies to the left of the block and black if it lies to the right.
For a block of the form $\wb\wa$, the colours are reversed. Hence
each other block supplies exactly one third point, even if it is
already closed. For even $d$, there are $h$ other blocks, and the
final $\wa$ supplies one more point. For odd $d$, there are $h+1$
other blocks. Thus in either case closing a block replaces $h+1$
three-point cofacets by one two-point cofacet. With $t$ closed blocks,
the cofacet count is therefore $N_t=\phi_0(d,d+3)-th$. Hence the
dual has $N_t$ vertices and is indecomposable by
Corollary~\ref{cor:affine-criterion}, since at least two blocks
are closed.
\end{proof}

\begin{figure}[htbp]
\centering
\includegraphics{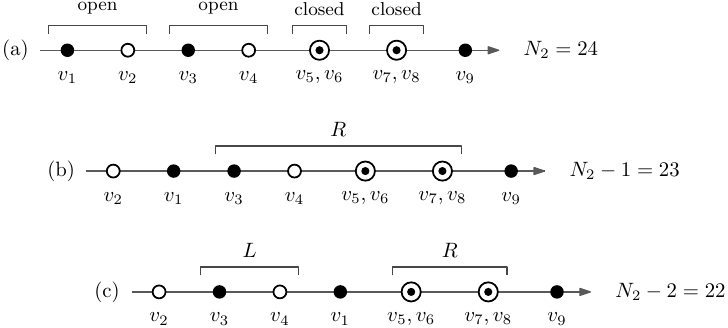}
\caption{Affine Gale diagrams for $d=6$ and $t=2$, read from left to right.
In (a) the last two blocks are closed. In (b) the first open
block is reversed and $L=\varnothing$. In (c) the block for
$v_3,v_4$ has moved from $R$ to $L$. The distinguished points
in (b) and (c) correspond to $v_1,v_2,v_9$.}
\label{fig:gale}
\end{figure}

Closing two blocks gives the upper bound $N_2$ in Lemma~\ref{lem:opening}. 
Figure~\ref{fig:gale}(a) illustrates Lemma~\ref{lem:closing-blocks} for $d=6$.

\subsection*{Rearranging blocks}
We next show that, by rearranging the points of a configuration
with $t$ closed blocks, we can obtain every integer between
$N_{t+1}$ and $N_t$, provided that at least two blocks remain open.

\begin{lemma}\label{lem:interval}
Suppose that $t\ge2$ blocks of the configuration preceding
Lemma~\ref{lem:closing-blocks} are closed and at least two
remain open. Then, for every integer $m$ with
$N_{t+1}\le m\le N_t$, there exists an indecomposable $d$-polytope
with $d+3$ facets and exactly $m$ vertices.
\end{lemma}

\begin{proof} Choose the $t$ blocks to close so that the first block remains
open. By Lemma~\ref{lem:closing-blocks}, the resulting affine
Gale diagram has $N_t$ cofacets.  Set aside the two points of this first block and, for even
$d$, the final black point. Call these points \emph{distinguished}.
Partition the other blocks into two sequences $L$ and $R$, either
of which may be empty. Arrange the points in the following order.
\[
\begin{array}{ll}
 d\text{ even} & \wb\quad L\quad\wa\quad R\quad\wa\\[3pt]
 d\text{ odd}  & \wb\quad L\quad\wa\quad R .
\end{array}
\]
Preserve the order of the two points within each block.
Only the two points of a closed block coincide.

Suppose first that $L$ is empty. For odd $d$ this gives the
configuration obtained by closing $t$ blocks, with $N_t$ cofacets.
For even $d$ the first open block is reversed, as in
Figure~\ref{fig:gale}(b). Each other block
still supplies exactly one point forming a three-point cofacet
with the two points of the first block. However, the three-point
cofacet formed by the first block and the isolated black point
is lost. Hence the cofacet count is $N_t-1$.

Henceforth $L$ is not necessarily empty. We count the three-point cofacets involving points from at
least two distinct blocks in $L\cup R$. We have three cases.
\begin{itemize}
\item Any three distinct blocks supply exactly two three-point
cofacets using one point from each block, one of each colour
pattern, $\wa\wb\wa$ and $\wb\wa\wb$.

\item Any two distinct blocks and a specified distinguished point
supply exactly one three-point cofacet using one point from each
block, since the colour and position of the distinguished point
determine the required colours of the other two points.

\item Given an open block and another block, exactly one point
of the latter forms a three-point cofacet with both points
of the open block.
\end{itemize}
Consequently, the number of these cofacets is independent of the
distribution of the blocks between $L$ and $R$.

No three-point cofacet consists entirely of distinguished points.
It remains to count those involving a single block and one or two
distinguished points. Figure~\ref{fig:interval-blocks} gives the
counts for the two possible placements of each block. For example,
in the first row the open block in $R$ gives $\wb\wa\wa\wb\wa$,
with four three-point cofacets. Moving the block from $R$ to $L$ gives
$\wb\wa\wb\wa\wa$, with three, so we have one fewer cofacet, a loss of one. This is the move from
Figure~\ref{fig:gale}(b) to Figure~\ref{fig:gale}(c).

\begin{figure}[htbp]
\centering
\renewcommand{\arraystretch}{1.6}
\begin{tabular}{@{}cc cc cc c@{}}
\toprule
$d$ & Block & In $R$ & Count & In $L$ & Count & Loss\\
\midrule
Even & Open
 & $\wb\;\wa\;\underbrace{\wa\wb}\;\wa$ & 4
 & $\wb\;\underbrace{\wa\wb}\;\wa\;\wa$ & 3 & 1\\[4pt]
Even & Closed
 & $\wb\;\wa\;\underbrace{\wx}\;\wa$ & 2
 & $\wb\;\underbrace{\wx}\;\wa\;\wa$ & 0 & 2\\[4pt]
\midrule
Odd & Open
 & $\wb\;\wa\;\underbrace{\wb\wa}$ & 2
 & $\wb\;\underbrace{\wb\wa}\;\wa$ & 0 & 2\\[4pt]
Odd & Closed
 & $\wb\;\wa\;\underbrace{\wx}$ & 1
 & $\wb\;\underbrace{\wx}\;\wa$ & 0 & 1\\[4pt]
\bottomrule
\end{tabular}
\caption{The underbrace identifies the block under consideration.
The other points are distinguished. Each count gives the number
of three-point cofacets in the displayed configuration. The loss
is the decrease in this count when the block is placed in $L$
instead of $R$.}
\label{fig:interval-blocks}
\end{figure}

The $t$ two-point cofacets persist. Thus the loss relative to
the configuration with $L=\varnothing$ is the sum of the
individual losses of the blocks in $L$.

Initially, $L=\varnothing$ and $R$ contains all the blocks except
the first open block. Thus $R$ contains $h$ blocks for even $d$
and $h+1$ for odd $d$, including at least one open block and at
least two closed blocks. We may move any subset of these blocks from
$R$ to $L$. By Figure~\ref{fig:interval-blocks}, each move incurs a
loss of one or two, and both losses occur.

Consider first a block of loss one. By moving it to $L$
or leaving it in $R$, we obtain losses of one and zero,
respectively. Suppose that, using some of the blocks, we can
attain every integer loss from zero to $\ell$, where $\ell\ge1$.
An additional block of loss one allows us to attain $\ell+1$,
while an additional block of loss two allows us to attain
$\ell+1$ and $\ell+2$, by adding two to $\ell-1$ and $\ell$, respectively.
Consequently, every integer loss from zero to the sum of all
the losses is attainable. Since there are at least $h$ blocks,
this sum is at least $h$.

For odd $d$ we start with $N_t$ cofacets and need losses from
zero to $h$. For even $d$ we start with $N_t-1$ cofacets and
need losses from zero to $h-1$, while $N_t$ itself is attained
by closing $t$ blocks without rearranging them.
Since $N_{t+1}=N_t-h$ by \eqref{eq:levels}, we obtain every
integer between $N_{t+1}$ and $N_t$.

It remains to verify the affine half-plane condition of
Lemma~\ref{lem:affine-half-plane}. Let $s$ be any point of the resulting configuration. 
Of the blocks in $L\cup R$, at least two are closed and at least
one is open. Since at most one of these blocks contains $s$,
at least two do not. Each of these lies entirely on one side of
$s$ and contains one point of each colour, so it contributes one point to
each count. Hence both counts are at least two.
Thus each configuration gives an affine Gale diagram of a
$d$-polytope with $d+3$ vertices. Its dual has $d+3$ facets and
one vertex for each cofacet. Since at least two closed blocks
occupy distinct positions, the dual is indecomposable by
Corollary~\ref{cor:affine-criterion}.
\end{proof}

\begin{example}
For $d=6$ and $t=2$, Figure~\ref{fig:gale}(a) gives
$\wa\wb\wa\wb\wx\wx\wa$, with $N_2=24$ cofacets.
Reversing the first open block gives $\wb\wa\wa\wb\wx\wx\wa$
in (b), with $23$ cofacets. Moving the other open block from
$R$ to $L$ gives $\wb\wa\wb\wa\wx\wx\wa$ in (c), with $22$.
If instead we move one closed block from $R$ to $L$ in (b),
the cofacet count is $21=N_3$.
\end{example}

\subsection*{Completion of the proof}
For any $d\ge 4$, there are at least $h+1$ blocks, so whenever $2\le t<h$ at least
two blocks remain open. For $h\ge3$, applying Lemma~\ref{lem:interval}
for $t=2,\ldots,h-1$ gives every integer between $N_h$ and $N_2$.
For $h=2$, closing two blocks already gives $N_h=N_2$.
By \eqref{eq:gap} and \eqref{eq:levels},
\[
\begin{aligned}
 B+1-N_h
 &= B+1-\phi_0(d,d+3)+h^2= h^2-\binom{h+2}{2}+2
  =\frac{(h-1)(h-2)}{2}\ge0.
\end{aligned}
\]
Thus $N_h\le B+1$, so for every integer from $B+1$ to
$N_2=B+\binom{h}{2}$ we obtain an indecomposable $d$-polytope
with $d+3$ facets and that many vertices. Each such polytope
is a counterexample to Smilansky's vertex--facet conjecture.
By \eqref{eq:counterexample-vertices}, the count $B+1$ is the least
possible vertex count, and every counterexample attaining it has
exactly $d+3$ facets.

Every $d$-polytope with $d+3$ vertices admits a rational
realisation, a result due to Perles \cite[Theorem~4.6]{BayLee93}.
By duality, the same holds for $d$-polytopes with $d+3$ facets,
for which indecomposability is a combinatorial property
\cite[Proposition~1]{WanYos26}.
Thus our counterexamples admit rational indecomposable realisations.

This completes the proof of Theorem~\ref{thm:min-max}.

\bibliographystyle{plain}
\bibliography{references} 
\end{document}